\documentclass[11pt,oneside,reqno]{amsart}
\usepackage[a4paper, total={450pt,675pt}]{geometry}

\usepackage[T1]{fontenc}
\usepackage{amssymb,bm}
\usepackage{dsfont}           
\usepackage{mathrsfs}         

\usepackage[dvipsnames]{xcolor}
\usepackage[
    colorlinks=true,
    linkcolor=NavyBlue,
    citecolor=NavyBlue,
    urlcolor=NavyBlue]{hyperref}

\usepackage{etoolbox}         
\usepackage{enumitem}         

\usepackage{tikz}             
\usepackage{subcaption}       
\usetikzlibrary{arrows,decorations.pathreplacing,angles,quotes}

\makeatletter
\patchcmd{\@tocline}{\hskip-\@tempdima}
  {\hskip-\@tempdima
   \ifcase#1\or\or\hskip 2em\or\hskip 2em\else\hskip 3em\fi}{}{}

\patchcmd{\@tocline}{\hfil}{\dotfill}{}{}
\makeatother
\usepackage[
    backend=biber,
    style=alphabetic,
    maxbibnames=10,
    sorting=nyt]{biblatex}

\DeclareLabelalphaTemplate{
  \labelelement{
    \field[final]{shorthand}
    \field{label}
    \field[strwidth=3]{labelname}}
  \labelelement{
    \field[strwidth=2,strside=right]{year}}
}

\DeclareFieldFormat[article,book,incollection,misc]{title}{#1}
\DeclareFieldFormat[inbook,incollection]{booktitle}{#1}
\DeclareFieldFormat[misc]{date}{\textit{preprint} (#1)}
\DeclareFieldFormat{pages}{#1}
\DeclareFieldFormat{doi}{\href{https://doi.org/#1}{DOI}}
\DeclareFieldFormat{archiveurl}{\href{#1}{DOI}}
\DeclareFieldFormat{arxivpreprint}{%
  arXiv\addcolon\space\nolinkurl{#1}\addcomma\space
  \href{https://doi.org/10.48550/arXiv.#1}{DOI}}
\renewbibmacro*{doi+eprint+url}{}
\renewbibmacro*{finentry}{%
  \newunit\newblock
  \ifboolexpr{
    test {\iffieldundef{journaltitle}} and test {\iffieldundef{booktitle}}
    and not test {\iffieldundef{eprint}}
    and (test {\iffieldequalstr{eprinttype}{arXiv}} or test {\iffieldequalstr{eprinttype}{arxiv}})
  }
    {\printfield[arxivpreprint]{eprint}}
    {\iffieldundef{doi}
       {\printfield[archiveurl]{url}}
       {\printfield{doi}}}%
  \finentry}
\renewbibmacro{in:}{%
  \ifentrytype{article}{}{\printtext{\bibstring{in}\intitlepunct}}}

\usepackage[capitalize,nameinlink]{cleveref}
\newtheorem{theorem}{Theorem}[section]

\newtheorem{lemma}[theorem]{Lemma}

\newtheorem{corollary}[theorem]{Corollary}

\newtheorem{remark}[theorem]{Remark}
\newtheorem{comment}[theorem]{Comment}

\numberwithin{equation}{section}

\AtBeginEnvironment{definition}{\crefalias{theorem}{definition}}
\AtBeginEnvironment{lemma}{\crefalias{theorem}{lemma}}
\AtBeginEnvironment{proposition}{\crefalias{theorem}{proposition}}
\AtBeginEnvironment{corollary}{\crefalias{theorem}{corollary}}
\AtBeginEnvironment{conjecture}{\crefalias{theorem}{conjecture}}
\AtBeginEnvironment{example}{\crefalias{theorem}{example}}
\AtBeginEnvironment{remark}{\crefalias{theorem}{remark}}
\AtBeginEnvironment{comment}{\crefalias{theorem}{comment}}
\AtBeginEnvironment{claim}{\crefalias{theorem}{claim}}
\crefname{section}{Sect.}{section}
\crefname{comment}{Comment}{Comments}
\crefname{claim}{Claim}{Claims}
\usepackage{cancel,soul}      
\setstcolor{red}

\newcommand{\Angle}[2]{\langle{#1,#2}\rangle}
\newcommand{\Brace}[1]{\lbrace{#1}\rbrace}

\renewcommand{\d}{\textrm{d}}

\newcommand{\les}{\lesssim}

\ifdefined\endcomment
  \let\APZcomment\comment
  \AddToHook{env/comment/begin}{%
    \let\APZnote\comment
    \def\comment{\let\comment\APZnote\APZcomment}}
\fi
\providecommand{\comment}{}
\renewcommand{\comment}[1]{\vskip.3cm
\fbox{\parbox{0.93\linewidth}{\footnotesize\color{red} #1}}\vskip.3cm}
\DeclareMathOperator{\ad}{ad}
\DeclareMathOperator{\Ad}{Ad}

\DeclareMathOperator{\bigO}{\textnormal{O}}

\DeclareMathOperator{\diag}{diag}
\DeclareMathOperator{\Hess}{Hess}
\DeclareMathOperator{\Id}{Id}

\DeclareMathOperator{\re}{Re}

\DeclareMathOperator{\Tr}{Tr}
\DeclareMathOperator{\vol}{vol}

\DeclareMathOperator{\SL}{SL}
\DeclareMathOperator{\SO}{SO}

\newcommand{\cchamber}{\overline{\fa^+}}

\newcommand{\posroots}{\Sigma^{+}}

\providecommand{\C}{}

\renewcommand{\C}{{\mathbb{C}}}

\newcommand{\R}{{\mathbb{R}}}

\newcommand{\X}{{\mathbb{X}}}

\newcommand{\cm}{{\mathcal{M}}}

\newcommand{\co}{{\mathcal{O}}}

\newcommand{\fa}{{\mathfrak{a}}}

\newcommand{\fg}{{\mathfrak{g}}}

\newcommand{\fk}{{\mathfrak{k}}}

\newcommand{\fm}{{\mathfrak{m}}}

\newcommand{\fp}{{\mathfrak{p}}}

\newcommand{\ft}{{\mathfrak{t}}}
\newcommand{\fu}{{\mathfrak{u}}}

\begin{document}

\title[Surjectivity of orbital means]{Surjectivity of orbital means\\ on noncompact symmetric spaces}

\author{Hong-Wei Zhang}
\date{}

\begin{abstract}
Let $\X=G/K$ be a Riemannian symmetric space of noncompact type. We prove that the mean value operator associated with any $K$-orbit maps $C^\infty(\X)$ onto itself. This answers a question raised by Christensen, Gonzalez and Kakehi [Surjectivity of mean value operators on noncompact symmetric spaces, J.~Funct.~Anal. 272 (2017), no.~9, 3610--3646] in arbitrary rank, including the case of singular orbits. Our proof relies on a new asymptotic expansion for shifted spherical functions. This expansion, which may be of independent interest, holds for every fixed orbit and is uniform in all real spectral directions, including those on the Weyl chamber walls.
\end{abstract}


\maketitle

\section{Introduction}
Let $\X=G/K$ be a Riemannian symmetric space of noncompact type, where $G$ is a connected semisimple Lie group with finite center, and $K$ is a maximal compact subgroup. Denote by $o=eK$ the origin of $\X$. For $y\in\X$ fixed, define the average of $u$ over $gK.y$ by
\begin{align*}
    M_y u(g.o)=\int_K \d k\,u(gk.y),
\end{align*}
where $\d k$ is the normalized Haar measure on $K$. Recall that the $K$-orbits are geodesic spheres centered at $o$ in rank one, while such a sphere may contain both regular and singular $K$-orbits in higher rank.

Let $\fg=\fk\oplus\fp$ be the Cartan decomposition and $\fa$ a maximal abelian subspace of $\fp$. We equip $\fp$ with the inner product $\Angle{\cdot}{\cdot}$ induced by the Killing form and identify $\fa$ with its dual $\fa^*$ via this inner product. Denote by $\fa^+$ the Weyl chamber associated with a system $\posroots$ of positive restricted roots. Each $K$-orbit in $\X$ contains a unique point $\exp H.o$ with $H\in\cchamber$. We write $M_H=M_{\exp H.o}$.

Christensen, Gonzalez and Kakehi \cite{CGK} proved that, for every $H\in\cchamber$, the mean value operator $M_H$ is surjective on $C^\infty(\X)$ in rank one and when $G$ is complex. In the general case, they assumed in addition that $\alpha(H)>C_{\X}>0$ for every $\alpha\in\posroots$, i.e., $H$ is away from Weyl chamber walls. We remove this restriction in this paper.

\begin{theorem}\label{thm:main}
For every $H\in\cchamber$, the mean value operator $M_H$ maps $C^\infty(\X)$ onto itself.
\end{theorem}

According to  \cite[Proposition~6.1]{CGK}, this surjectivity property follows if the elementary spherical function $\varphi_\lambda(\exp H)$ is \emph{slowly decreasing}. Recall that an entire function $F$ on $\fa_\C$ is called slowly decreasing if there exist $A,B,D>0$ such that
\begin{align}\label{eq:sd}
    \sup_{\substack{\lambda\in\fa_\C\\|\lambda-\xi|\le A\log(2+|\xi|)}} |F(\lambda)|
    \ge B(1+|\xi|)^{-D}\qquad\forall\xi\in\fa,
\end{align}
see \cite[Definition~2.1]{CGK}. Gonzalez, Wang and Kakehi \cite[Theorem~3.1]{GWK} later proved that this condition is indeed necessary. Our aim is therefore to establish the slow decrease of $\lambda\mapsto\varphi_\lambda(\exp H)$ for every $H\in\cchamber$, by proving that, for each $\xi\in\fa$, the logarithmic ball in \eqref{eq:sd} contains a point $\lambda$ at which the required lower bound holds.

We write $F_H(\lambda)=\varphi_\lambda(\exp H)$ for every $H\in\cchamber$. Let $\co_H=\Ad(K)H$ be the adjoint $K$-orbit of $H$, and denote its dimension by 
\begin{align*}
    d_H=\dim\co_H=\sum_{\alpha\in\posroots_H}m_\alpha,
\end{align*}
where $\posroots_H=\Brace{\alpha\in\posroots:\alpha(H)>0}$ is the set of positive roots that do not vanish on $H$, and $m_\alpha$ is the multiplicity of $\alpha$.

The key to establishing \eqref{eq:sd} is the following asymptotic expansion for the shifted elementary spherical function.

\begin{theorem}\label{thm:main2}
For every $H\in\cchamber\setminus\{0\}$, there exist positive constants $c$ and $L$, depending on $H$, such that, for $t=L\log|\xi|$,
\begin{align}\label{fml:asymptotic}
    F_H(\xi- i tH)
    =c\,
    e^{i\Angle{\xi}{H}+t|H|^2}
    \prod_{\alpha\in\posroots_H}\left(t+ i\frac{\alpha(\xi)}{\alpha(H)}\right)^{-m_\alpha/2}
    \left(1+\bigO\left(\frac{1}{\log|\xi|}\right)\right)
\end{align}
as $|\xi|\to\infty$, uniformly in the direction of $\xi\in\fa$. In particular, there exists $c'>0$ such that
\begin{align}\label{est:lower}
    |F_H(\xi- i tH)|\ge c'\,e^{t|H|^2}|\xi| ^{-d_H/2},
\end{align}
provided $|\xi|$ is sufficiently large.
\end{theorem}

\begin{remark}\label{rmk:asymptotic}
In the expansion \eqref{fml:asymptotic}, $H$ is fixed while $\xi$ may lie on any Weyl chamber wall. For instance, on $\X=\SL(3,\R)/\SO(3)$, the positive restricted roots are $\alpha_{ij}=e_i-e_j$ for $1\le i<j\le3$. Take $H=\diag(s,s,-2s)$ and $\xi=\diag(r,-2r,r)$ with $s>0$ fixed and $r\to\infty$. Since $\alpha_{12}(H)=\alpha_{13}(\xi)=0$, the product in \eqref{fml:asymptotic} then reduces to
\begin{align*}
    t^{-1/2}\left(t- i\frac{r}{s}\right)^{-1/2}.
\end{align*}
This example shows that the asymptotic formula remains valid even when $H$ and $\xi$ are simultaneously singular.
\end{remark}

\paragraph{\bf Strategy and organization.}
In Section~\ref{sec:lemmata}, we use Duistermaat's change of variables \cite{Dui84} to express $F_H$ as an oscillatory integral over $\co_H$. We then apply the local normal form of Hilgert, Neeb and Plank \cite{HNP} to find local coordinates near $H$, in which the phase difference is exactly quadratic for every $\xi\in\fa$. In Section~\ref{sec:proofs}, we combine these two lemmata to establish the asymptotic expansion of the shifted spherical function $F_H(\xi-itH)$, from which we deduce the slow decrease of $F_H$ and hence the surjectivity of $M_H$.

\section{Two key lemmata}\label{sec:lemmata}
Let $G=KAN$ be the Iwasawa decomposition and denote by $A:G\to\fa$ the Iwasawa projection. The elementary spherical function has the integral formula
\begin{align}\label{fml:spherical}
    F_H(\lambda)
    = \varphi_\lambda(\exp H)
    = \int_K \d k\, e^{( i\lambda-\rho)(A(\exp H\,k))},
\end{align}
where $\rho=\frac12\sum_{\alpha\in\posroots}m_\alpha\alpha$ denotes the half sum of the positive roots counted with multiplicities.

For $H\in\fa$, let $\mu_H$ be the $K$-invariant probability measure on $K\exp(H).o$ defined by
\begin{align*}
    \int_\X \d\mu_H(x)\,f(x)
    = \int_K \d k\, f(k\exp(H).o).
\end{align*}
Therefore, we may write 
\begin{align*}
    M_H f(g.o)
    = \int_K \d k\,f(gk\exp(H).o)
    = \int_\X \d\mu_H(x)\,f(g.x)
    = (f*\mu_{-H})(g.o).
\end{align*}
Moreover, the spherical Fourier transform of $\mu_{-H}$ is given by
\begin{align}\label{fml:spherical transform}
    \widetilde{\mu}_{-H}(\lambda)
    = \int_K \d k \, \varphi_{-\lambda}(k\exp(-H)\cdot o)
    = \varphi_{-\lambda}(\exp(-H)\cdot o)
    = F_H(\lambda).
\end{align}

Let $P$ be the orthogonal projection from $\fp$ to $\fa$. We shall need the following lemma to express the elementary spherical function as an integral over $\co_H$.
\begin{lemma}\label{lem:orbit}
For every $H\in\cchamber$, there is a strictly positive function $b_H\in C^\infty(\co_H)$ such that
\begin{align}\label{fml:orbit}
    F_H(\lambda)
    =
    \int_{\co_H} \d\vol_{\co_H}(Y)\,
    b_H(Y) \, e^{i\lambda(PY)}\qquad \forall\lambda\in\fa_\C,
\end{align}
where $\d\vol_{\co_H}$ denotes the induced Riemannian volume measure on $\co_H$.
\end{lemma}

\begin{proof}
Define by $\pi_H(k):=\Ad(k^{-1})H$ the projection from $K$ to $\co_H$. It follows from \cite[Theorem~1.1]{Dui84} that there exists a real analytic function $\Psi:\fp\to K$ such that $\Phi_H(k):= k\Psi(\pi_H(k))$ defines a diffeomorphism of $K$, and
\begin{align*}
    A\left(\exp(\Ad(\Psi(Y)^{-1})Y)\right)=PY\qquad \forall Y\in\fp.
\end{align*}
Intuitively, this is the known fact that, by suitably rotating $Y$ within its $K$-orbit, one can make the Iwasawa projection coincide with the orthogonal projection of the original vector $Y$.

Setting $Y=\pi_H(k)$, we write
\begin{align*}
    A(\exp H\,\Phi_H(k))
    &=A(k^{-1}\exp H\,k\Psi(Y))\\
    &=A(\exp Y\,\Psi(Y))\\
    &=A(\Psi(Y)^{-1}\exp Y\,\Psi(Y))\\
    &=A\big(\exp(\Ad(\Psi(Y)^{-1})Y)\big)=P\pi_H(k),
\end{align*}
since the Iwasawa projection is left $K$-invariant. Then, changing variables $k'=\Phi_H(k)$ in \eqref{fml:spherical} gives
\begin{align*}
    F_H(\lambda)
    &=\int_K \d k'\, e^{( i\lambda-\rho)(A(\exp H\,k'))}\\
    &=\int_K \d k\, |J_H(k)|\, e^{( i\lambda-\rho)(A(\exp H\,\Phi_H(k)))}\\
    &=\int_K \d k\, |J_H(k)|\, e^{-\rho(P\pi_H(k))}\, e^{i\lambda(P\pi_H(k))},
\end{align*}
where $J_H$ denotes the Jacobian determinant of $\Phi_H$. Since $\Phi_H$ is a diffeomorphism, $|J_H|$ is smooth and strictly positive.

We now show that $|J_H(k)|$ depends on $k$ only through $\pi_H(k)$. Let 
\begin{align*}
    K_H=\Brace{h\in K:\Ad(h)H=H}
\end{align*}
be the stabilizer of $H$ in $K$. For every $h\in K_H$, we have $\pi_H(hk)=\pi_H(k)$ and hence
\begin{align*}
    \Phi_H(hk)=hk\Psi(\pi_H(hk))=h\Phi_H(k).
\end{align*}
By the left invariance of $\d k$, it follows that $J_H(hk)=J_H(k)$ for all $h\in K_H$. In other words, $J_H$ is constant on each fiber $K_H k$ of $\pi_H$. Since $\pi_H$ induces a diffeomorphism from $K_H\backslash K$ onto $\co_H$, there exists a strictly positive function $j_H\in C^\infty(\co_H)$ such that
\begin{align*}
    |J_H(k)|=j_H(\pi_H(k))\qquad \forall k\in K.
\end{align*}

It remains to transform the normalized Haar measure $\d k$ on $K$ into the normalized Riemannian volume measure on $\co_H$ via $\pi_H$. Note that, for any $f\in C(\co_H)$, we have
\begin{align*}
    \int_K \d k'\, f(\Ad(k'^{-1})Y)
    &=\int_K \d k'\, f(\Ad(k'^{-1}k^{-1})H)\\
    &=\int_K \d k'\, f(\pi_H(kk'))\\
    &=\int_K \d k'\, f(\pi_H(k')),
\end{align*}
which is independent of $Y$. Since $\Ad(K)$ acts on $\fp$ by isometries, then preserves the induced Riemannian volume measure on $\co_H$.  Integrating both sides over $\co_H$ then gives
\begin{align*}
    \vol(\co_H)\int_K \d k'\, f(\pi_H(k'))
    &=\int_K \d k'\int_{\co_H} \d\vol_{\co_H}(Y)\, f(\Ad(k'^{-1})Y)\\
    &=\int_K \d k'\int_{\co_H} \d\vol_{\co_H}(Y)\, f(Y)\\
    &=\int_{\co_H} \d\vol_{\co_H}(Y)\, f(Y).
\end{align*}
Applying this identity to $f(Y)=j_H(Y)e^{( i\lambda-\rho)(PY)}$, we prove \eqref{fml:orbit} with 
\begin{align*}
    b_H(Y)=j_H(Y)\vol(\co_H)^{-1}e^{-\rho(PY)},
\end{align*}
which is smooth and strictly positive on $\co_H$.
\end{proof}

To derive \eqref{fml:asymptotic} from \eqref{fml:orbit}, we consider the shift $\lambda=\xi- i tH$ with $\xi\in\fa$ and $t>0$. Denote by $\ell_\xi(Y)=\Angle{\xi}{PY}=\Angle{\xi}{Y}$ on $\co_H$. Since $|Y|=|H|$ for all $Y\in\co_H$, we have
\begin{align}\label{eq:height}
    \ell_H(Y)=\Angle{H}{PY}=\Angle{H}{Y}=|H|^2-\frac12|Y-H|^2.
\end{align}
It follows that
\begin{align}\label{eq:shifed F}
    F_H(\xi- i tH)=e^{t|H|^2}\int_{\co_H}\d\vol_{\co_H}(Y)\,b_H(Y)\,e^{-\frac{t}{2}|Y-H|^2}\,e^{i\ell_\xi(Y)}.
\end{align}
Note that the Gaussian factor localizes the integral near $H$ as $t\to\infty$. We will determine a system of local coordinates near $H$, independent of $\xi$, in which all the functions $\ell_\xi-\ell_\xi(H)$ are quadratic forms.

\begin{lemma}\label{lem:quadratic}
For every $H\in\cchamber$, there exist smooth local coordinates $x=(x_\alpha)_{\alpha\in\posroots_H}\mapsto Y(x)$ of $\co_H$ near $H$, with $Y(0)=H$ and $x_\alpha\in\R^{m_\alpha}$, such that
\begin{align}\label{fml:quadratic}
    \ell_\xi(Y(x))=\ell_\xi(H)-\frac12\sum_{\alpha\in\posroots_H}\frac{\alpha(\xi)}{\alpha(H)}\,|x_\alpha|^2\qquad \forall\xi\in\fa.
\end{align}
The vectors $\partial_{x_j}Y(0)$, $1\le j\le d_H$, form an orthonormal basis of $T_H\co_H$. Moreover, in these coordinates we have $|Y(x)-H|^2=|x|^2$.
\end{lemma}

\begin{remark}
Using the same notations as in Remark \ref{rmk:asymptotic}, we illustrate \eqref{fml:quadratic} in the case $\X=\SL(3,\R)/\SO(3)$. Take $H=\diag(s,s,-2s)$ with $s>0$, then $\posroots_H=\Brace{\alpha_{13},\alpha_{23}}$. Note that $H=sI_3-3se_3e_3^{T}$, and
\begin{align*}
    \co_H=\Brace{sI_3-3suu^{T}:u\in\mathbb S^2}.
\end{align*}
For $Y\in\co_H$ near $H$, $u$ near $e_3$. Write $Y=sI_3-3suu^{T}$ with $u=(u_1,u_2,\sqrt{1-u_1^2-u_2^2})$. We have
\begin{align*}
    |Y-H|^2
    = B_{\mathfrak{sl}(3,\R)}(Y-H,Y-H)
    = 6 \Tr ((Y-H)^2)
    = 108s^2(u_1^2+u_2^2).
\end{align*}
Therefore, we take $x_{13}=6\sqrt{3}\,su_1$ and $x_{23}=6\sqrt{3}\,su_2$ as local coordinates and then obtain, for every $\xi=\diag(\xi_1,\xi_2,\xi_3)\in\fa$,
\begin{align*}
    \ell_\xi(Y)-\ell_\xi(H)
    &= 6 \Tr (\xi(Y-H))\\
    &= -18s\big((\xi_1-\xi_3)u_1^2+(\xi_2-\xi_3)u_2^2\big)\\
    &= -\frac12\left(\frac{\alpha_{13}(\xi)}{\alpha_{13}(H)}x_{13}^2+\frac{\alpha_{23}(\xi)}{\alpha_{23}(H)}x_{23}^2\right).
\end{align*}
In particular, for $\xi=\diag(r,-2r,r)$, we have $\alpha_{13}(\xi)=0$ and hence
\begin{align*}
    \ell_\xi(Y)-\ell_\xi(H)=\frac{r}{2s}x_{23}^2.
\end{align*}
 A reason why the same local coordinates work for all $\xi\in\fa$ in this example is that $\fa$ consists of diagonal matrices. Only the diagonal entries of $Y-H$ contribute to $\ell_\xi(Y)-\ell_\xi(H)$, and these are all quadratic forms in $u_1$ and $u_2$ since $u_3^2-1=-u_1^2-u_2^2$.
\end{remark}

\begin{remark}
In fact, one can establish an asymptotic expansion of $\ell_\xi-\ell_\xi(H)$ near $H$ by a direct computation. For every $Z\in\fk$, denote by $\gamma_Z(s)=\Ad(\exp sZ)H$ the curve on $\co_H$ passing through $H$ at $s=0$. Recall that 
\begin{align*}
    T_H\co_H=\Brace{\gamma_Z'(0)=[Z,H]:Z\in\fk}=[\fk,H].
\end{align*}
Since $\fa$ is abelian, we have
\begin{align*}
    (\d\ell_\xi)_H([Z,H])
    =\left.\frac{\d}{\d s}\right|_{s=0}\ell_\xi(\gamma_Z(s))
    =\Angle{\xi}{[Z,H]}
    =B_{\fg}(Z,[H,\xi])=0.
\end{align*}
where $B_{\fg}$ is the Killing form on $\fg$.  Therefore, $H$ is a critical point of $\ell_\xi$ for every $\xi\in\fa$. For the Hessian, recall the orthogonal decomposition of $\fk$ with respect to $-B_{\fg}$, see, for instance, \cite[Chapter~VII, Lemma~11.3]{Hel78},
\begin{align*}
    \fk=\fm\oplus\bigoplus_{\alpha\in\posroots}\fk_\alpha,
\end{align*}
where $\fm$ is the centralizer of $\fa$ in $\fk$ and $\fk_\alpha$ is the $m_\alpha$-dimensional subspace of $\fk$ corresponding to the root $\alpha$. For $Z\in\fk$, denote by $Z_\alpha$ its orthogonal projection onto $\fk_\alpha$. Applying \cite[Proposition~1.4]{DKV} with $k=e$, $w=1$, $X=\xi$, and $f_{\xi,H}(\exp sZ)=\ell_\xi(\gamma_Z(s))$, we obtain
\begin{align}\label{fml:Hess}
    \Hess_H\ell_\xi([Z,H],[Z,H])
    =\left.\frac{\d^2}{\d s^2}\right|_{s=0}\ell_\xi(\gamma_Z(s))
    =-\sum_{\alpha\in\posroots_H}\alpha(H)\alpha(\xi)|Z_\alpha|_{\fk}^2,
\end{align}
where $|Z_\alpha|_{\fk}^2=-B_{\fg}(Z_\alpha,Z_\alpha)$. Hence, one can give a second-order Taylor expansion of $\ell_\xi$ at $H$. However, Lemma~\ref{lem:quadratic} aims to find a single system of local coordinates on $\co_H$, in which all higher-order terms vanish for every $\xi\in\fa$. 
\end{remark}

\begin{proof}[Proof of Lemma~\ref{lem:quadratic}]
This lemma is essentially an explicit reformulation of \cite[Lemma 2.1 and Lemma 2.2]{HNP} in the setting of symmetric spaces. Hilgert, Neeb and Plank have already explained in their Section 5 how to reduce the problem of projecting a $K$-orbit in $\fp$ onto $\fa$ to a problem on a coadjoint orbit of the compact dual group, which carries a symplectic structure. For the reader's convenience, we briefly recall the argument.

\medskip
Note that $\posroots_H$ is empty for $H=0$, then \eqref{fml:quadratic} is immediate. Assume that $H\neq0$. Let $U$ be the simply connected compact Lie group with Lie algebra $\fu=\fk\oplus i\fp$. We identify $\fu$ with its dual by the negative Killing form $\Angle{\cdot}{\cdot}_{\fu}$, so that $\Angle{i X}{i Y}_{\fu}=\Angle{X}{Y}$ for $X,Y\in\fp$. Let $\sigma$ be the involution of $\fu$ given by $\sigma(Z+ i X)=Z- i X$ for $Z\in\fk$ and $X\in\fp$. Since $\tau=-\sigma$ fixes $p:= i H$, we know from \cite[Lemma~5.21]{HNP} that $\tau$ induces an antisymplectic involution of the coadjoint orbit $\cm=\Ad(U)p$. Denote its fixed point set by
\begin{align*}
    \cm^\tau=\Brace{q\in\cm:\tau(q)=q}=\cm\cap i\fp.
\end{align*}
Since $K$ is connected, $i \co_H$ is the orbit of $p$ under the connected subgroup of $U$ with Lie algebra $\fk$, \cite[Lemma~5.23]{HNP} tells us that $i\co_H$ is the connected component of $\cm^\tau$ containing $p$. 

Let $T$ be the closure of $\exp(i\fa)$ in $U$ and denote by $\ft$ its Lie algebra. Then $\ft$ is abelian and contains $ i\fa$. Note that the automorphism of $U$ induced by $\sigma$ acts on $T$ by inversion, then $\ft$ is indeed a subspace of $i\fp$. By maximality, we have $\ft=i\fa$. As explained in \cite[p.~154]{HNP}, the moment map for the adjoint action of $U$ on $\cm$ is simply the inclusion $\cm\hookrightarrow\fu$. Then, restricting the $U$-action to $T$, the corresponding moment map is $P'|_{\cm}:\cm\to i\fa$, where $P'$ denotes the orthogonal projection from $\fu$ onto $i\fa$. Since $P'(Z+ iY)= iPY$ for every $Z\in\fk$ and $Y\in\fp$, we have
\begin{align*}
    \Angle{i\xi}{P'|_{\cm}(iY)}_{\fu}
    = \Angle{i\xi}{i PY}_{\fu}
    = \Angle{\xi}{PY}
    = \ell_\xi(Y),
\end{align*}
for all $Y\in\co_H$ and $\xi\in\fa$. Moreover, for every $q=Z+iY\in\mathcal M$, we also have
\begin{align*}
    P'|_{\cm}(\tau(q))
    = P'|_{\cm}(-Z + iY)
    = i PY
    = P'|_{\cm}(q),
\end{align*}
i.e., $P'|_{\cm}$ is $\tau$-invariant. 

\medskip
We can now apply \cite[Lemma~2.1]{HNP} with $m_0=p$. Since $T$ fixes $p$, we have $T_0=T$ and $T_1=\{e\}$ in their notation. Note that $T_p(T.p)=\{0\}$, the local part then reduces to $V=T_p\cm=[p,\fu]$. The action of $t\in T$ on $V$ is $\Ad(t)|_V$ and $\tau_V=\tau|_V$. We know from the same lemma that there exists a diffeomorphism $\kappa$ from a neighborhood of $0$ in $V$ onto a neighborhood of $p$ in $\cm$ such that
\begin{align*}
    \kappa(0)=p,\qquad \kappa\circ\tau_V=\tau\circ\kappa.
\end{align*}

Since $i\co_H$ coincides with $\cm^\tau$ near $p$, we need to determine those $v\in V$ near $0$ for which $\kappa(v)$ is fixed by $\tau$. Note that $\kappa(v)\in\cm^\tau$ if and only if $\tau_V v=v$. It suffices therefore to determine the fixed subspace $V^{\tau_V}=\Brace{v\in V:\tau_Vv=v}$. Recall that $[\fp,\fk]\subset\fp$ and $[\fp,\fp]\subset\fk$.  Since $p=iH$, we have
\begin{align*}
    [p,\fk]=i[H,\fk]\subset i\fp
    \qquad\textnormal{and}\qquad
    [p,i\fp]=-[H,\fp]\subset\fk.
\end{align*}
Hence $V=[p,\fu]=[p,\fk]\oplus[p,i\fp]$. For every $v\in V$, write $v=v_1+v_2$ with $v_1\in[p,\fk]$ and $v_2\in[p,i\fp]$. Since $\tau_V=\tau|_V$ and $\tau$ acts as $\Id$ on $i\fp$ and as $-\Id$ on $\fk$, we obtain
\begin{align*}
    \tau_V v=\tau(v_1)+\tau(v_2)=v_1-v_2.
\end{align*}
It follows that $\tau_V v=v$ if and only if $v_2=0$. Therefore,
\begin{align*}
    V^{\tau_V}=[p,\fk]=i[H,\fk]=iT_H\co_H.
\end{align*}
The restriction of $\kappa$ to $V^{\tau_V}$ hence gives a diffeomorphism from a neighborhood of $0$ in $iT_H\co_H$ onto a neighborhood of $p$ in $i\co_H$. In particular, for every $v\in V^{\tau_V}$ near $0$, we may write $Y=-i\kappa(v)\in\mathcal O_H$. Then
\begin{align*}
    \ell_\xi(Y)-\ell_\xi(H)
    =\langle i\xi,P'(iY)\rangle_{\mathfrak u}
    -\langle i\xi,P'(iH)\rangle_{\mathfrak u}
    =\langle i\xi,P'(\kappa(v))-p\rangle_{\mathfrak u}.
\end{align*}
By \cite[Lemma~2.2 and its proof]{HNP}, the last expression equals $\Phi_V(v)(i\xi)$. Since $T$ fixes $p$, its action on $V$ is the restriction of that of the stabilizer of $p$ in $U$. Thus $\Phi_V(v)=\Psi_V(v)|_{\ft}$ in the notation of \cite[p.~156]{HNP}, both moment maps are normalized to vanish at $0$. Writing $v=[p,Z]$ with $Z\in\fk$, we obtain
\begin{align*}
    \Angle{i\xi}{P'(\kappa(v))-p}_{\fu}
    =\frac12\Angle{p}{(\ad Z)^2i\xi}_{\fu},
\end{align*}
where
\begin{align*}
    \Angle{p}{(\ad Z)^2i\xi}_{\fu}
    =\Angle{p}{[Z,[Z,i\xi]]}_{\fu}
    =\Angle{\xi}{[Z,[Z,H]]}
    =\left.\frac{\d^2}{\d s^2}\right|_{s=0}\ell_\xi(\gamma_Z(s)).
\end{align*}
According to the formula \eqref{fml:Hess}, it follows that
\begin{align}\label{fml:ell diff}
    \ell_\xi(Y)-\ell_\xi(H)
    =-\frac12\sum_{\alpha\in\posroots_H}\alpha(H)\alpha(\xi)|Z_\alpha|_{\fk}^2.
\end{align}

To choose coordinates on $V^{\tau_V}$, we take $\xi=H$ in \eqref{fml:Hess}. Since $\gamma_Z(0)=H$, we know from \eqref{eq:height} that, for every $Z\in\fk$,
\begin{align}\label{fml:hess quad}
    \sum_{\alpha\in\posroots_H}\alpha(H)^2|Z_\alpha|_{\fk}^2
    =-\left.\frac{\d^2}{\d s^2}\right|_{s=0}\ell_H(\gamma_Z(s))
    =|\gamma_Z'(0)|^2=|[Z,H]|^2=|[p,Z]|_{\fu}^2.
\end{align}
In particular, if $[p,Z]=[p,Z']$, applying this identity to $Z-Z'$ gives $Z_\alpha=Z'_\alpha$ for every $\alpha\in\posroots_H$.

For each $\alpha\in\posroots_H$, we identify $\fk_\alpha$ with $\R^{m_\alpha}$ by choosing an orthonormal basis with respect to $-B_{\fg}$. Since \eqref{fml:hess quad} implies that $|[p,Z_\alpha]|_{\mathfrak u}^2=\alpha(H)^2|Z_\alpha|_{\mathfrak k}^2$, for every $v=[p,Z]$ and $\alpha\in\posroots_H$, we may define
\begin{align*}
    x_\alpha=\alpha(H)Z_\alpha\in\R^{m_\alpha}.
\end{align*}
Hence $v\mapsto x=(x_\alpha)_{\alpha\in\posroots_H}$ is a linear isometry of $V^{\tau_V}$ onto $\bigoplus_{\alpha\in\posroots_H}\R^{m_\alpha}=\R^{d_H}$ with inverse
\begin{align*}\textstyle
    v(x)=\left[p,\sum_{\alpha\in\posroots_H} x_\alpha/\alpha(H)\right].
\end{align*}

By restricting to suitable neighborhoods of the points in the last row, the composition of the following maps
\begin{align*}
    \begin{array}{ccccccc}
        \R^{d_H} &\longrightarrow& iT_H\co_H &\longrightarrow& i\co_H &\longrightarrow& \co_H\\
        x &\longmapsto& v(x) &\longmapsto& \kappa(v(x)) &\longmapsto& -i\kappa(v(x))\\
        0 &\longmapsto& 0 &\longmapsto& iH &\longmapsto& H.
    \end{array}
\end{align*}
is still a diffeomorphism. Hence $Y(x)=-i\kappa(v(x))$ gives smooth local coordinates on $\co_H$ centered at $H$. Substituting $|Z_\alpha|_{\fk}^2=|x_\alpha|^2/\alpha(H)^2$ in \eqref{fml:ell diff} yields \eqref{fml:quadratic} for every $\xi\in\fa$ in the same coordinates.

Finally, we obtain $|Y(x)-H|^2=|x|^2$ by taking $\xi=H$ in \eqref{fml:quadratic} and comparing it with \eqref{eq:height}. Since $Y(0)=H$, it follows that
\begin{align*}
    \Angle{\partial_{x_j}Y(0)}{\partial_{x_k}Y(0)}
    = \frac12\left.\partial_{x_j}\partial_{x_k}|Y(x)-H|^2\right|_{x=0}
    = \delta_{jk}\qquad 1\le j,k\le d_H.
\end{align*}
Hence the vectors $\partial_{x_j}Y(0)$ form an orthonormal basis of $T_H\co_H$. The proof is therefore complete.
\end{proof}

\section{Proofs of the main results}\label{sec:proofs}
We know from Lemma~\ref{lem:quadratic} that the shift $\lambda=\xi-itH$ implies a Gaussian integral with complex coefficients $t+i\alpha(\xi)/\alpha(H)$ in a neighborhood of $H$. Since $|\xi|\to\infty$, the factor $\alpha(\xi)$ may vanish or remain bounded. We shall need the following Gaussian integral estimate.

\begin{lemma}\label{lem:gauss}
Let $a\in C_c^\infty(\R^d)$ and $q_j=t+ i s_j$ with $t\ge1$ and $s_j\in\R$ for $1\le j\le d$. Then
\begin{align}\label{eq:gauss}
    \int_{\R^d} \d x\, a(x)\exp\left(-\frac12\sum_{j=1}^d q_jx_j^2\right)
    =
    (2\pi)^{d/2}\left(\prod_{j=1}^d q_j^{-1/2}\right)\left(a(0)+\bigO_a(t^{-1})\right),
\end{align}
uniformly in $(s_1,\ldots,s_d)\in\R^d$. Here $q_j^{1/2}$ denotes the square root of $q_j$ with positive real part.
\end{lemma}

\begin{proof}
We deduce from the Fourier inversion and the Fourier transform of the Gaussian that
\begin{align*}
    \int_{\R^d} \d x\, a(x)\exp\left(-\frac12\sum_{j=1}^d q_jx_j^2\right)
    =(2\pi)^{d/2}\prod_{j=1}^d q_j^{-1/2}\,\frac{1}{(2\pi)^d}\int_{\R^d}\d\eta\,\widehat a(\eta)\exp\left(-\frac12\sum_{j=1}^d\frac{\eta_j^2}{q_j}\right).
\end{align*}
Using the inequality $|e^{-z}-1|\le|z|$ for $\re z\ge0$, we obtain
\begin{align*}
    \left|\exp\left(-\frac12\sum_{j=1}^d\frac{\eta_j^2}{q_j}\right)-1\right|
    \le\frac12\sum_{j=1}^d\frac{\eta_j^2}{|q_j|}
    \le\frac{|\eta|^2}{2t}.
\end{align*}
The lemma therefore follows from the rapid decrease of $\widehat a$.
\end{proof}

Now we prove our main results, starting with the shifted spherical function expansion. 
\begin{proof}[Proof of Theorem~\ref{thm:main2}]
Fix $H\in\cchamber\setminus\{0\}$ and $t\ge1$. For $\xi\in\fa$, $\lambda=\xi- i tH$, and $Y\in\co_H$, we rewrite \eqref{eq:shifed F} as 
\begin{align*}
    e^{- i\Angle{\xi}{H}-t|H|^2}F_H(\xi- i tH)
    =\int_{\co_H}\d\vol_{\co_H}(Y)\,b_H(Y)\,e^{-\frac{t}{2}|Y-H|^2}\,e^{i(\ell_\xi(Y)-\ell_\xi(H))}.
\end{align*}
Let $0\le\chi\le1$ be a smooth cutoff function, supported in the coordinate neighborhood of Lemma~\ref{lem:quadratic}, and equal to $1$ near $H$. We split the above integral into $I_1(H,\xi)$ and $I_2(H,\xi)$ by inserting $\chi$ and $1-\chi$, respectively.

Let us first study 
\begin{align*}
    I_1(H,\xi)
    =
    \int_{\co_H}\d\vol_{\co_H}(Y)\,\chi(Y)\,b_H(Y)\,e^{-\frac{t}{2}|Y-H|^2}\,e^{i(\ell_\xi(Y)-\ell_\xi(H))}.
\end{align*}
Write $x=(x_\alpha)_{\alpha\in\posroots_H}$ as in Lemma~\ref{lem:quadratic} and denote its $d_H$ components by $x_1,\ldots,x_{d_H}$. Let $\Omega\subset\R^{d_H}$ be an open neighborhood of $0$ on which the local coordinates $x\mapsto Y(x)$ are defined. In these coordinates, the induced Riemannian volume measure is given by
\begin{align*}
    \d\vol_{\co_H}(Y(x))=\sqrt{\det g(x)}\,\d x,\qquad
    g_{jk}(x)=\Angle{\partial_{x_j}Y(x)}{\partial_{x_k}Y(x)}.
\end{align*}

Set $a(x)=\chi(Y(x))\,b_H(Y(x))\sqrt{\det g(x)}$ for $x\in \Omega$. Since $\chi$ has compact support in $Y(\Omega)$, extending $a$ by zero outside $\Omega$ gives a function in $C_c^\infty(\R^{d_H})$ independent of $t$ and $\xi$. By Lemma~\ref{lem:quadratic}, we also have $Y(0)=H$ and $g_{jk}(0)=\delta_{jk}$, so that
\begin{align*}
    a(0)=\chi(H)b_H(H)\sqrt{\det g(0)}=b_H(H)>0.
\end{align*}
Changing the variables from $Y$ to $Y(x)$ in the integral $I_1(H,\xi)$, we obtain
\begin{align*}
    I_1(H,\xi)
    =\int_{\Omega} \d x\,a(x)\,e^{-\frac{t}{2}|Y(x)-H|^2}\,e^{i(\ell_\xi(Y(x))-\ell_\xi(H))},
\end{align*}
where
\begin{align*}
    -\frac{t}{2}|Y(x)-H|^2+ i\big(\ell_\xi(Y(x))-\ell_\xi(H)\big)
    &=-\frac12\sum_{\alpha\in\posroots_H}\left(t+ i\frac{\alpha(\xi)}{\alpha(H)}\right)|x_\alpha|^2,
\end{align*}
according to \eqref{fml:quadratic} and the identity $|Y(x)-H|^2=|x|^2$.

For each $\alpha\in\posroots_H$, denote by $q_\alpha=t+ i\alpha(\xi)/\alpha(H)$ and $x_\alpha=(x_{\alpha,1},\ldots,x_{\alpha,m_\alpha})$. We deduce from Lemma \ref{lem:gauss} that
\begin{align*}
    I_1(H,\xi)
    &=\int_{\R^{d_H}}\d x\,a(x)\exp\left(-\frac12\sum_{\alpha\in\posroots_H}\sum_{j=1}^{m_\alpha}q_\alpha x_{\alpha,j}^2\right)\\
    &=(2\pi)^{d_H/2}\prod_{\alpha\in\posroots_H}\prod_{j=1}^{m_\alpha}q_\alpha^{-1/2}\left(a(0)+\bigO(t^{-1})\right)\\
    &=(2\pi)^{d_H/2}\prod_{\alpha\in\posroots_H}q_\alpha^{-m_\alpha/2}\left(b_H(H)+\bigO(t^{-1})\right),
\end{align*}
where the remainder estimate depends only on $a$ and is therefore independent of $\xi$. In particular, if $\alpha(\xi)=0$, the corresponding factor is $t^{-m_\alpha/2}$.

Now, we turn to the estimate of 
\begin{align*}
    I_2(H,\xi)
    =
    \int_{\co_H}\d\vol_{\co_H}(Y)\,(1-\chi(Y))\,b_H(Y)\,e^{-\frac{t}{2}|Y-H|^2}\,e^{i(\ell_\xi(Y)-\ell_\xi(H))}.
\end{align*}
Since $\chi=1$ near $H$, there exists $\delta>0$ such that $\frac12|Y-H|^2\ge\delta$ on the support of $1-\chi$. Hence,
\begin{align*}
    |I_2(H,\xi)|
    \le e^{-\delta t}\int_{\co_H}\d\vol_{\co_H}(Y)\,b_H(Y)=e^{-\delta t}F_H(0).
\end{align*}

Choose $L>0$ such that $\delta L\ge d_H/2+1$ and let $t=L\log|\xi|$. Then $t\ge1$ for $|\xi|$ sufficiently large. Moreover, we have
\begin{align*}
    |q_\alpha|
    \le L\log|\xi|+\frac{|\alpha(\xi)|}{\alpha(H)}
    \le\left(L+\max_{\beta\in\posroots_H}\frac{|\beta|}{\beta(H)}\right)|\xi|
    \le C|\xi|,
\end{align*}
since $\beta(H)>0$ for all $\beta\in\posroots_H$. We then deduce that
\begin{align*}
    |I_2(H,\xi)|\prod_{\alpha\in\posroots_H}|q_\alpha|^{m_\alpha/2}
    &\le F_H(0)e^{-\delta t}(C|\xi|)^{d_H/2} \\
    &= C^{d_H/2} F_H(0)|\xi|^{d_H/2-\delta L}
    \les |\xi|^{-1} 
    \les t^{-1},
\end{align*}
since $F_H(0)=\varphi_0(\exp H)$ is bounded by $1$ for all $H\in\fa$.

\medskip
Combining the estimates for $I_1(H,\xi)$ and $I_2(H,\xi)$, we obtain
\begin{align*}
    e^{- i\Angle{\xi}{H}-t|H|^2}F_H(\xi- i tH)\prod_{\alpha\in\posroots_H}q_\alpha^{m_\alpha/2}
    &=\left(I_1(H,\xi)+I_2(H,\xi)\right)\prod_{\alpha\in\posroots_H}q_\alpha^{m_\alpha/2}\\
    &=(2\pi)^{d_H/2}b_H(H)+\bigO(t^{-1})
\end{align*}
uniformly in the direction of $\xi$. Taking $c=(2\pi)^{d_H/2}b_H(H)>0$, we then proved \eqref{fml:asymptotic}.

\medskip
Denote the remainder in the asymptotic expansion \eqref{fml:asymptotic} by $E(\xi)$. Since $E(\xi)=\bigO((\log|\xi|)^{-1})$, then $|E(\xi)|\le1/2$ for $|\xi|$ sufficiently large. We then deduce that
\begin{align*}
    |F_H(\xi- i tH)|
    \ge \frac{c}{2}e^{t|H|^2}\prod_{\alpha\in\posroots_H}|q_\alpha|^{-m_\alpha/2}
    \ge \frac{c}{2C^{d_H/2}}e^{t|H|^2}|\xi|^{-d_H/2}.
\end{align*}
This proves \eqref{est:lower} with $c'=c/(2C^{d_H/2})$.
\end{proof}

We now use the asymptotic expansion of the shifted spherical function established above to prove the surjectivity of the mean value operator $M_H$.
\begin{proof}[Proof of Theorem~\ref{thm:main}]
Recall that the surjectivity of the mean value operator $M_H$ on $C^\infty(\X)$ is equivalent to the slow decrease of $\lambda\mapsto F_H(\lambda)$ in the sense of \eqref{eq:sd}. For $H=0$, we have $F_0\equiv1$ and $M_0=\Id$. Fix $H\in\cchamber\setminus\{0\}$.

\medskip
Choose $r_0>1$ such that \eqref{est:lower} holds whenever $|\xi|\ge r_0$. For such $\xi$, let $t=L\log|\xi|$ as in Theorem~\ref{thm:main2} and take $\lambda=\xi- i tH$. Then
\begin{align*}
    |\lambda-\xi|&=t|H|=L|H|\log|\xi|\le L|H|\log(2+|\xi|),
\end{align*}
and
\begin{align*}
    |F_H(\lambda)|&\ge c'\,e^{t|H|^2}|\xi|^{-d_H/2}\ge c'(1+|\xi|)^{-d_H/2}.
\end{align*}
For $|\xi|<r_0$, one may choose $\lambda=0$. Then we have
\begin{align*}
    |\lambda-\xi|&=|\xi|<r_0\le\frac{r_0}{\log 2}\log(2+|\xi|),
\end{align*}
and 
\begin{align*}
    |F_H(\lambda)|&=F_H(0)\ge \varphi_0(\exp H)\,(1+|\xi|)^{-d_H/2}.
\end{align*}
Hence, the slow decrease condition is fulfilled for all $\xi\in\fa$ by taking
\begin{align*}
    A=\max\left\{L|H|,\frac{r_0}{\log 2}\right\},\qquad B=\min\{c',\varphi_0(\exp H)\},\qquad D=\frac{d_H}{2}.
\end{align*}
The proof is therefore complete.
\end{proof}

According to \cite[Theorem~6.7]{GWK}, the slow decrease of $F_H$ and \eqref{fml:spherical transform} imply immediately the following corollary.
\begin{corollary}
The mean value operator $M_H$ admits a fundamental solution for every $H\in\cchamber$.
\end{corollary}

\vspace{20pt}
\printbibliography

\vspace{20pt}
\address{
\noindent\textsc{Hong-Wei Zhang:}
\href{mailto:zhanghw@hit.edu.cn}{zhanghw@hit.edu.cn}\\
Institute for Advanced Study in Mathematics, Harbin Institute of Technology, China}
\end{document}